\documentclass[11pt,a4paper]{amsart}

\usepackage[T1]{fontenc}
\usepackage{lmodern}
\usepackage{amsmath,amssymb}
\usepackage[margin=28mm]{geometry}
\usepackage{microtype}
\usepackage{tikz}
\usetikzlibrary{arrows.meta}
\usepackage[hidelinks]{hyperref}

\newtheorem{theorem}{Theorem}[section]
\newtheorem{corollary}[theorem]{Corollary}

\newtheorem{lemma}[theorem]{Lemma}

\theoremstyle{definition}
\newtheorem{definition}[theorem]{Definition}
\newtheorem{problem}{Problem}[section]

\theoremstyle{remark}
\newtheorem{remark}[theorem]{Remark}

\title[The Fatou--Julia decomposition]
    {The Fatou--Julia decomposition of potential-compatible foliations in $\mathbb{P}^2$}

\author{Sahil Gehlawat}
\address{Department of Mathematics, Indian Institute of Technology Jodhpur,
    Jodhpur 342030, India}
\email{sahilg@iitj.ac.in}

\subjclass[2020]{Primary 37F75, 32S65. Secondary 37D20, 32E40}
\keywords{Holomorphic foliation, Fatou set,
    Julia set, leaf closures, exceptional minimal set, harmonic current, Jouanolou foliation}
\date{16 December 2026}

\begin{document}

\begin{abstract}
Let $\operatorname{Fol}(\mathbb P^2,d)$ be the set of holomorphic foliations of degree $d$ in $\mathbb{P}^2$. This article concerns with an open subset $\mathcal{U}_{d} \subset \operatorname{Fol}(\mathbb P^2,d)$ which we call as potential-compatible foliations. We had previously established that these foliations are structurally stable, satisfy Anosov conjecture and has no dense leaves. In this article, we study the Fatou-Julia decomposition of such foliations. We prove that the Fatou set is open and dense in $\mathbb{P}^2$ and every Julia leaf is dense in the Julia set. As a consequence, we establish that Julia set is the support of the unique normalized positive directed harmonic current and such foliations don't admit an exceptional minimal set. As we proved in an earlier work that the degree $d$ Jouanolou foliation $\mathcal{J}_{d} \in \mathcal{U}_{d}$, therefore all these observations are true for $\mathcal{J}_{d}$.
\end{abstract}

\maketitle

\section{Introduction}

Let $\Pi\colon \mathbb C^3\setminus\{0\}\to\mathbb P^2$ be the
projective map and let $R=\sum_{j=1}^3 z_j\partial/\partial z_j$
be the radial field. A holomorphic foliation $\mathcal F$ of
degree $d$ on $\mathbb P^2$ is represented by a homogeneous
polynomial vector field $V$ of degree $d$ on $\mathbb C^3$ for
which the singular set
\[
    S=\operatorname{Sing}(\mathcal F)
      =\{[z]\in\mathbb P^2: V(z)\in\mathbb C z\}
\]
is finite. At a regular point $[z]$ the vector $D\Pi_z(V(z))$
spans the tangent line. The maximal connected integral curves
of this line field are the regular leaves. We identify $V$
with $aV+PR$ for $a\in\mathbb C^*$ and $P$ homogeneous of
degree $d-1$. We write
$\operatorname{Fol}(\mathbb P^2,d)$ for the space of these
foliations and give it the usual coefficient topology.
%as in \cite[Section~1]{Gehlawat}.

Two very important and basic questions concerning the foliations are the conformal type of a leaf and its closure in $\mathbb P^2$. The Anosov conjecture
asks whether, outside a countable union of proper algebraic
subsets of $\operatorname{Fol}(\mathbb P^2,d)$ for $d\geq 2$,
the leaves are biholomorphic to the unit disc, apart from
at most countably many annuli
\cite[Problem~8.10]{IlyashenkoHilbert} \cite{Deroin}.

The second question concerns with the closure of leaves and this is what will study in this article. The first density results concern polynomial differential
equations in the affine plane. Khudai-Verenov and Il'yashenko
studied families in which the line at infinity is invariant.
For generic members of these families every regular leaf off
that line is dense \cite{KhudaiVerenov,IlyashenkoICM}
\cite[Section~3.1]{Deroin}. Loray and Rebelo found an open set in
$\operatorname{Fol}(\mathbb P^2,d)$, for each $d\geq 2$, in
which every regular leaf is dense \cite{LorayRebelo}.

In these minimal examples every leaf accumulates at every
singularity. For a general foliation it is open whether every
leaf closure meets even one singularity. A leaf closure
disjoint from $S$ would contain a compact saturated set
minimal for inclusion, called an exceptional minimal set.
Camacho, Lins Neto and Sad proved that such a set, if it exists,
is unique and meets every algebraic curve
\cite{CamachoLinsNetoSad}. Camacho and de Figueiredo excluded it
for the Jouanolou foliations in degrees $2$ through $5$
\cite{CamachoDeFigueiredo}.

The density results also shaped the study of perturbations.
For generic polynomial equations as above, Il'yashenko showed
that a topological conjugacy close to the identity can be
replaced by a projective transformation
\cite{IlyashenkoICM} \cite[Section~3.1]{Deroin}. The minimal
foliations in the open sets of Loray and Rebelo are locally
rigid in this sense as well \cite{LorayRebelo}.
These results made local rigidity a central part of the theory.
Structural stability asks whether every sufficiently small
perturbation is topologically conjugate to the original
foliation. A conjugacy here is a homeomorphism of $\mathbb P^2$
carrying singularities to singularities and leaves to leaves.

Alvarez and Deroin proved structural stability for the quadratic
Jouanolou foliation \cite{AlvarezDeroin}. The degree-$d$
Jouanolou foliation $\mathcal J_d$ is induced by the homogeneous
field
\begin{equation}\label{eq:jouanolou-field}
    V_d =
        z_2^d \frac{\partial}{\partial z_1}
        + z_3^d \frac{\partial}{\partial z_2}
        + z_1^d \frac{\partial}{\partial z_3}.
\end{equation}
For $d\geq 2$ it has no invariant algebraic curve
\cite{Jouanolou}. For $\mathcal J_2$, Alvarez and Deroin showed
that the Fatou set is a disc bundle over the Klein quartic
and obtained the leaf topology predicted by the Anosov
conjecture in a neighbourhood of $\mathcal J_2$.
In \cite{Gehlawat}, we used a homogeneous potential adapted to
$V_d$ to extend structural stability and the description of
leaf topology to every $d\geq 2$. The Fatou set is a disc
bundle over a curve of genus $d(d+1)/2$, and no leaf is dense
in the projective plane.

The disc bundle describes the leaves within the Fatou set. We
ask which points of the Julia set belong to their closures.
We write $F$ for the Fatou set and $J=\mathbb P^2\setminus F$
for the Julia set, which contains $S$. The two definitions of
these notion of Fatou and Julia sets for a holomorphic foliation agree in our setting (see Remark~\ref{rem:fatou-julia}).

Harmonic currents give a second description of leaf
accumulation. Forn{\ae}ss and Sibony proved uniqueness of the
normalized positive directed harmonic current $T$ on
$\mathbb P^2$ when all singularities are hyperbolic and there is
no invariant algebraic curve \cite{FornaessSibony}. The
ergodic theorem of Dinh, Nguy\^en and Sibony puts its support in
the closure of every regular leaf \cite[Theorem~1.1]{DinhNguyenSibony}.
This support is called the limit set in
\cite[Section~2.5]{DeroinDupontKleptsynLimit}. We ask when the
limit set is the entire Julia set and whether it accounts for
all points of accumulation outside a leaf.

We use the same real field as in the homogeneous-potential
construction in \cite{Gehlawat}. For a fixed smooth positive
balanced homogeneous potential $H$ on $\mathbb C^3\setminus\{0\}$,
we write $\mathcal C_H(d)$ for the class of $H$-compatible
foliations of degree $d$. These are foliations which satisfy property $P_B(H)$ (which gives a
transverse surface $B$ of leafwise sinks), property $P_S(H)$ (which
makes each complex singularity a source of the real field), and  strict positivity of the Levi form
of $\log H$ in non-radial directions. 
%over the compact set $\Lambda$ outside the sink and source basins. 
The precise
conditions are in Definition~\ref{def:h-compatible}. We call a
foliation \emph{potential-compatible} if it is $H$-compatible
for some such potential $H$.

\begin{theorem}\label{thm:main}
Let $\mathcal F$ be a potential-compatible foliation of degree
$d\geq 2$ on $\mathbb P^2$. Then
\begin{enumerate}
    \item The Fatou set $F$ is nonempty, open and dense.

    \item There is a unique normalized positive directed harmonic
    current $T$, and $\operatorname{supp} T=J$.

    \item The closure of every regular leaf $L$ is
    \[
        \overline L =
        \begin{cases}
            J, & L\subset J,\\
            L\cup J, & L\subset F .
        \end{cases}
    \]

    \item Every regular leaf accumulates at every singularity.
    In particular, there is no exceptional minimal set.
\end{enumerate}
\end{theorem}

For $H(z)=\lVert z\rVert^2$, the Levi condition holds in all
projective directions, and $P_B(H)$ and $P_S(H)$ are the
original conditions of Alvarez and Deroin.

\begin{corollary}\label{cor:jouanolou}
For every $d\geq 2$, the conclusions of Theorem~\ref{thm:main}
hold for $\mathcal J_d$ and for every degree-$d$ foliation in
a neighbourhood of $\mathcal J_d$. They also hold throughout the
connected component of the structurally stable locus containing
$\mathcal J_d$. Every regular leaf in this component accumulates
at all $d^2+d+1$ singularities.
\end{corollary}

\begin{remark}
Corr\^ea and Reis established the absence of exceptional minimal
sets for $\mathcal J_d$ and its small perturbations in all degrees
$d\geq 2$ \cite[Theorem~3 and Corollary~28]{CorreaReis}.
Their results on singularities in leaf closures are discussed in
Section~\ref{sec:questions}.
\end{remark}

%To determine the Julia set, we first find a leaf whose closure
%repels the real flow. The components of its complement are Stein.
%On the boundary of a neighbourhood of this closure, the
%Brunella--Ghys classification supplies a transverse metric or a
%transverse holomorphic section. Extension across the Stein
%complement rules out the section. The metric and the expansion of
%holonomy then show that the closure contains every Julia leaf.

\noindent \textbf{Organisation.}
In Section~\ref{sec:fatou-julia}, we recall the compatibility conditions
and the Fatou-Julia decomposition corresponding to potential compatible foliations. In
Section~\ref{sec:julia-leaf}, we determine the closure of a Julia
leaf. In Section~\ref{sec:fatou-leaf}, we determine the closure of
a Fatou leaf and prove that the Fatou set is dense.
In Section~\ref{sec:current}, we identify the support of the harmonic
current. In Section~\ref{sec:applications}, we apply the results to the Jouanolou foliations and
their perturbations. We close
with remarks and some open questions in Section~\ref{sec:questions}.

\section{The Fatou--Julia decomposition}\label{sec:fatou-julia}

\subsection{The real field and the compatibility conditions}

Choose a homogeneous representative $\widehat V$ of $\mathcal F$.
When $z$ is replaced by $az$, the vector $D\Pi_z(\widehat V(z))$
is multiplied by $a^{d-1}$. It therefore gives 
%a section of
%$T\mathbb P^2\otimes\mathcal O(d-1)$, or equivalently 
a map
$\mathcal O(1-d)\to T\mathbb P^2$. Away from $S$, this identifies
$\mathcal O(1-d)$ with the tangent line bundle of the foliation.
We write $T_{\mathcal F}\simeq\mathcal O(1-d)$ for its extension
to $\mathbb P^2$. Along a general line the normal component of
the map is a section of $\mathcal O_{\mathbb P^1}(d)$, so $d$
counts the tangencies with that line, with multiplicity.

We use the representative
\[
    V=\widehat V-\frac{\operatorname{div}\widehat V}{d+2}R
\]
of zero divergence. It is unique up to a nonzero constant factor
\cite[Lemma~4.1]{AlvarezDeroin}. In the conditions below we
require $V$ to have no zero in $\mathbb C^3\setminus\{0\}$.

Let $H$ be a smooth positive function on $\mathbb C^3\setminus\{0\}$
such that
\[
    H(az)=|a|^pH(z), \qquad a\in\mathbb C^*,
\]
for some $p>0$. This is the balanced homogeneity of $H$. Put
$N=H^{1/p}$ and $f=-\log H$. On a complex integral curve of $V$,
with complex time coordinate $\zeta$, use the metric
\[
    g=N^{2d-2}\,|d\zeta|^2.
\]
A homothety by $a$ rescales complex time by $a^{1-d}$, so it
preserves $g$ and changes $f$ by the constant $-p\log|a|$.
Consequently the leafwise gradient $\widetilde W=\nabla_g f$
projects to a smooth real field $W$ on $\mathbb P^2$. Write
$\Phi^t$ for its real flow and $\widetilde\Phi^t$ for the lifted
flow.

Let $B$ be the projective image of the set where the derivative
$H_\zeta$ along $V$ is zero. If $V(z)=\kappa z$ at a projective
singularity, then $\kappa\ne 0$ and $H_\zeta(z)=p\kappa H(z)/2$ by
balanced homogeneity. Thus $B$ is disjoint from $S$. The zero
set of $W$ is $B\cup S$. The conditions from
\cite[Definition~3.3]{Gehlawat} are the following.

\begin{enumerate}
    \item[$P_B(H)$]
    At every zero of $H_\zeta$ one has
    $H_{\zeta\bar\zeta}>|H_{\zeta\zeta}|$. Equivalently, each
    point of $B$ is a nondegenerate sink for $W$ along its
    complex leaf.

    \item[$P_S(H)$]
    Every singularity of $\mathcal F$ is hyperbolic and is a
    hyperbolic source for $W$. A complex singularity is
    hyperbolic if the two eigenvalues of a local defining
    field are nonzero and have nonreal ratio.
\end{enumerate}

The equivalence in $P_B(H)$ follows from the real Hessian of
$-\log H$ at a leafwise critical point. The form
$i\partial\bar\partial\log H$ descends to $\mathbb P^2$ since
two local homogeneous sections differ by a nonvanishing
holomorphic scalar. We call the descended form the projective
Levi form of $\log H$.

For a compact invariant set $A$, write $\operatorname{Att}(A)$
and $\operatorname{Rep}(A)$ for its basins under $\Phi^t$ in
positive and negative time. Thus $x\in\operatorname{Att}(A)$ if
the distance from $\Phi^t(x)$ to $A$ tends to zero as $t\to+\infty$.
In $\operatorname{Rep}(A)$ the same holds as $t\to-\infty$.
Set
\begin{equation}\label{eq:hyperbolic-set}
    \Lambda=\mathbb P^2\setminus
        \bigl(\operatorname{Att}(B)\cup\operatorname{Rep}(S)\bigr).
\end{equation}

\begin{samepage}
\begin{definition}\label{def:h-compatible}
Fix $H$ as above and $d\geq 2$. The class $\mathcal C_H(d)$
consists of the foliations in $\operatorname{Fol}(\mathbb P^2,d)$
whose normalized field is nowhere zero off the origin,
which satisfy $P_B(H)$ and $P_S(H)$, and for which the
Levi form of $\log H$ is strictly positive in the
non-radial directions.
A foliation in $\mathcal C_H(d)$ is called $H$-compatible.

A foliation is \emph{potential-compatible} if it is
$H$-compatible for some smooth positive balanced homogeneous
potential $H$.
\end{definition}
\end{samepage}

These definitions are independent of the constant factor in $V$.
Replacing $V$ by $\alpha V$ multiplies both sides of the
$P_B(H)$ inequality by $|\alpha|^2$ and multiplies $W$ by
$|\alpha|^2$. This changes the speed of its flow and leaves
the basins and $\Lambda$ the same.

For a potential-compatible foliation we fix one compatible
potential $H$ and use the corresponding field $W$ and set $B$.

The normal line bundle on the regular locus extends to
$N_{\mathcal F}\simeq\mathcal O(d+2)$ on $\mathbb P^2$.
This follows by taking determinants using
$T_{\mathcal F}\simeq\mathcal O(1-d)$. The set
$B$ is nonempty. If it were empty, the regular field $W$ on
a projective line disjoint from $S$ would give a nowhere
vanishing real section of $\mathcal O(1-d)$ on that line, whose
Euler number is $1-d\ne 0$.

\subsection{The sink basin and the Fatou set}

By $P_B(H)$ and the implicit function theorem, $B$ is a smooth
compact surface transverse to the complex leaves. There is a
closed plaque neighbourhood $U_B$ of $B$ with smooth boundary
$Z$, on which $W$ points strictly inward. The function
$df(\widetilde W)=|\widetilde W|_g^2$ descends to $\mathbb P^2$ and
vanishes precisely on $B$. Thus, for a constant $a>0$,
\begin{equation}\label{eq:growth}
    f(\widetilde\Phi^t(z))-f(z)\geq at
\end{equation}
along lifted positive orbit segments above
$\mathbb P^2\setminus\operatorname{int}U_B$. This is the estimate
used in the basin construction of Alvarez and Deroin
\cite[Theorem~5.1]{AlvarezDeroin}. With the homogeneous potential
the same construction gives a holomorphic submersion
\[
    \pi\colon \operatorname{Att}(B)\longrightarrow B
\]
whose fibres are whole leaves and form a smooth locally trivial
disc bundle \cite[Section~7]{Gehlawat}.
Here $B$ is given its transverse complex structure. Every
orbit of the basin outside $B$ crosses $Z$ exactly once.

The metric $N$ on the tautological line induces a smooth
normal metric on $N_{\mathcal F}$. Write $D_\perp\Phi^t$
for the derivative on the normal line, which is the derivative
of holonomy along the orbit. The Bott connection calculation
of \cite[Lemma~6.2]{AlvarezDeroin} gives, for $v\ne 0$,
\[
    \frac{\lVert D_\perp\Phi^t(v)\rVert}{\lVert v\rVert}
    =
    \left(\frac{N(z)}{N(\widetilde\Phi^t(z))}\right)^{d+2}.
\]
The formula uses the divergence-free representative, and the
metric enters through the two endpoint norms
\cite[Section~6.2]{Gehlawat}. In particular,
\begin{equation}\label{eq:normal-expansion}
    \lVert D_\perp\Phi^t(v)\rVert\geq e^{ct}\lVert v\rVert,
    \qquad c=\frac{(d+2)a}{p}>0,
\end{equation}
on the regular segments considered in \eqref{eq:growth}.

\begin{remark}\label{rem:fatou-julia}
For a potential-compatible foliation, the Fatou--Julia
decompositions of Ghys, G\'omez-Mont and Saludes
\cite{GhysGomezMontSaludes} and Asuke \cite{Asuke} agree.
For the sink surface $B$ of any compatible potential $H$,
the common sets are
\begin{equation}\label{eq:fatou-basin}
    F=\operatorname{Att}(B),
    \qquad J=\mathbb P^2\setminus\operatorname{Att}(B).
\end{equation}
\end{remark}

\begin{proof}
For the Euclidean potential this is Proposition~7.1 of
Alvarez and Deroin \cite{AlvarezDeroin}. The argument uses the
basin fibration and the transverse expansion
\eqref{eq:normal-expansion}, which also hold for $H$
\cite[Section~7]{Gehlawat}.

Pull back a Hermitian metric on $B$ by $\pi$.
This gives a holonomy-invariant transverse metric on the basin.
It is bounded from below with respect to the normal metric on
$U_B$ by compactness, and the same bound holds outside $U_B$
by \eqref{eq:normal-expansion} up to the first crossing of $Z$.
The hyperbolic singularities give a compactly generated
holonomy pseudogroup \cite[Example~2.10]{AsukeSingular}.
Asuke's metric criterion places the basin in the Fatou set
\cite[Propositions~4.12 and~4.24]{AsukePseudogroups}.

A regular positive orbit outside the basin avoids $U_B$ and
eventually stays in a compact part of the regular locus, since
the singularities are sources. Its holonomy derivatives are
unbounded by \eqref{eq:normal-expansion}, so the criterion in
\cite[Section~7]{AlvarezDeroin} puts it in the Julia set. The
basin is thus precisely the Asuke Fatou set. Its components
are wandering, with trivial holonomy and smooth leaf space.
The comparison for wandering components
\cite[Theorem~4.18]{Asuke} gives the same set for the definition
of Ghys, G\'omez-Mont and Saludes.
\end{proof}

\noindent In particular, \eqref{eq:normal-expansion} holds for every
positive orbit segment through a regular point of $J$. We record two consequences of the transverse surface $B$.
First, it is connected, and
\begin{equation}\label{eq:base-genus}
    g(B)=\frac{d(d+1)}{2}.
\end{equation}
To see this, orient $B$ by its transverse complex structure.
The real section of $\mathcal O(1-d)$ inducing $W$ vanishes
transversely at $B$ and is nonzero as a section at $S$, since
$H_\zeta\ne 0$ there. At a sink its derivative along the leaf
has positive real determinant. The resulting zero-set
orientation is the transverse orientation, so
$[B]=(1-d)[\ell]$ for a projective line $\ell$. If $C$ is a
component with $[C]=n[\ell]$, its tangent bundle is the real
bundle underlying $N_{\mathcal F}|_C$, and its normal bundle
is the real leaf tangent bundle along $C$. Hence
\[
    \chi(C)=(d+2)n,\qquad n^2=(1-d)n .
\]
There is one component with $n=1-d$, of genus $d(d+1)/2$.
Any other component would have $n=0$ and genus one. These are
the characteristic class calculations of
\cite[Lemma~11.3]{AlvarezDeroin}.

If $C$ were a genus-one component, a nowhere vanishing
holomorphic vector field on $C$ would lift via $D\pi$ to a
holomorphic normal section on $F_C=\pi^{-1}(C)$, invariant
under leaf holonomy. As $x$ approaches the boundary of $F_C$,
the positive time $t(x)$ to reach $Z\cap F_C$ tends to infinity.
Indeed, bounded times would put a limit point in a compact flow
image of $Z\cap F_C$ contained in $F_C$. Inverse holonomy and
\eqref{eq:normal-expansion} give an upper bound $C_0e^{-ct(x)}$
for the norm of the lifted section. It therefore extends
continuously by zero on the regular locus. In each flow box
its coefficient in the transverse coordinate is continuous
and holomorphic wherever it is nonzero. Rad\'o's theorem makes
it holomorphic everywhere. This section vanishes over the
component of genus $d(d+1)/2$, hence vanishes on the connected
regular locus. This contradiction proves \eqref{eq:base-genus}.

Second, there is no invariant algebraic curve. Indeed, an
invariant curve $C$ would meet $B$ only at transverse positive
intersections in the regular locus. This contradicts
$[B]\cdot[C]=(1-d)\deg C<0$.

\subsection{The set outside the two basins}

The set $\Lambda$ in \eqref{eq:hyperbolic-set} is compact and
regular. It is the maximal
invariant set outside the interiors of small trapping
neighbourhoods of $B$ for $W$ and of $S$ for $-W$. In particular,
it is locally maximal.

The expansion in \eqref{eq:normal-expansion} is one half of
the hyperbolicity on $\Lambda$. For the other half, write
$\omega_g$ for the leafwise area form of the metric induced
by $g$. The norm $|\omega_g(v,W)|$ on
$T_{\mathbb R}\mathcal F/\mathbb RW$ has logarithmic derivative
$\operatorname{div}_g W=\Delta_g f$ along the flow
\cite[Lemma~6.1]{AlvarezDeroin}. Positivity of the projective
Levi form on the leaf directions over $\Lambda$ makes this
derivative strictly negative there. By compactness it is
bounded above by a negative constant. Thus the leaf tangent
quotient contracts uniformly. The invariant-complement lemma
\cite[Lemma~8.2]{AlvarezDeroin}, applied to the flow line in
the leaf tangent plane and then to the reversed flow on the
normal quotient, gives the hyperbolic splitting. Its weak
stable plane is the real tangent plane of $\mathcal F$.

Every regular Julia orbit has its positive limit set in
$\Lambda$. Source neighbourhoods cannot be entered in
positive time, and the orbit of a regular point starting in
such a neighbourhood leaves it. Hence a positive limit set
avoids $S$. Since it is compact and invariant, it also avoids
$\operatorname{Rep}(S)$. It avoids $F$ because $J$ is closed
and invariant. The stable set theorem for locally maximal
hyperbolic sets now gives
\begin{equation}\label{eq:julia-stable}
    J\setminus S=\operatorname{Att}(\Lambda)=W^{ws}(\Lambda),
\end{equation}
where $W^{ws}(\Lambda)$ is the union of the weak stable
manifolds of points of $\Lambda$
\cite[Proposition~8.5 and Corollary~8.6]{AlvarezDeroin}.
Each weak stable manifold is contained in a complex leaf.
Indeed, its strong stable direction contracts in positive
time, so any nonzero normal projection of that direction
would contradict \eqref{eq:normal-expansion}. The weak stable
manifolds are two-dimensional over $\mathbb R$. They are open
in their respective complex leaves, and partition $J\setminus S$.
Thus the weak stable manifolds are precisely the regular
Julia leaves.

This regular Julia set is nonempty. The singularities are
simple zeros of the section of $T\mathbb P^2\otimes\mathcal O(d-1)$,
so their number is
$c_2(T\mathbb P^2\otimes\mathcal O(d-1))=d^2+d+1$. A local
separatrix of any of them has holonomy with multiplier of
modulus different from one. Its leaf cannot belong to the
Fatou fibration, whose fibres have trivial holonomy. Thus
every singularity is in the closure of a regular Julia leaf,
and \eqref{eq:julia-stable} also shows that $\Lambda$ is nonempty.

\section{A Julia leaf}\label{sec:julia-leaf}

\subsection{The closure of a Julia leaf}

The chain recurrent set of the flow on $\Lambda$ is a finite
disjoint union of basic sets $\Gamma_1,\ldots,\Gamma_k$. Each
is locally maximal and topologically transitive. This is the
spectral decomposition for a locally maximal hyperbolic set
without fixed points. The positive and negative limit sets of
an orbit in $\Lambda$ are connected and contained in the
nonwandering set, which agrees with the chain recurrent set
here. Thus each of these limits lies in one basic set
\cite[Section~5.3]{FisherHasselblatt}.

Draw an arrow $\Gamma_i\to\Gamma_j$, with $i\ne j$, if an orbit
in $\Lambda$ has its negative limit in $\Gamma_i$ and its
positive limit in $\Gamma_j$. A cycle would put all the basic
sets on the cycle in a single chain component, so there are no
cycles. The same chain argument shows that an orbit whose
two limits are in the same basic set belongs to that basic
set. Choose a basic set $\Gamma_0$ with no incoming arrow,
and let $L_0$ be a leaf through $\Gamma_0$.

\begin{lemma}\label{lem:repeller}
For $K=\overline{L_0}$ one has
\[
    K\cap\Lambda=\Gamma_0,\qquad
    K\setminus S=W^{ws}(\Gamma_0).
\]
Every regular leaf in $K$ is dense in $K$. There is a smooth
compact neighbourhood $V$ of $K$ such that $-W$ points
strictly into $V$ on its boundary. Every point of $V\setminus K$
leaves $V$ in positive time.
\end{lemma}

\begin{proof}
The weak stable manifold through any point $q$ of $\Gamma_0$
meets $\Gamma_0$ densely. In any nonempty relatively open
subset of $\Gamma_0$, take a point $x$ with dense forward
orbit. Such points are dense by transitivity and the Baire
theorem. For arbitrarily large $t$, the point $\Phi^t(x)$ is
close to $q$. Local product structure gives a point of
$\Gamma_0$ in the strong unstable disc of $\Phi^t(x)$ and
the weak stable manifold of $q$. Flowing this point back by
time $t$ puts it arbitrarily close to $x$ and keeps it in
the weak stable manifold of $q$.

By \eqref{eq:julia-stable}, the forward limit of every point
of $L_0$ lies in $\Gamma_0$. If the point belongs to $\Lambda$,
its negative limit must also lie in $\Gamma_0$, since there is
no incoming arrow. The point therefore belongs to $\Gamma_0$.

Now let $x\in K\cap\Lambda$. Take points $x_j\in L_0$ tending to
$x$ and project them along local complex plaques onto a small
strong unstable disc through $x$. The projected points
$y_j$ still belong to $L_0$, and their negative orbits are
asymptotic to the negative orbit of $x$. In particular they
do not belong to $\operatorname{Rep}(S)$. They are Julia
points, so \eqref{eq:hyperbolic-set} puts them in $\Lambda$.
It follows that $y_j\in\Gamma_0$ and then $x\in\Gamma_0$.
The density just proved on $\Gamma_0$ gives the reverse
inclusion $\Gamma_0\subset K$.

The closure of a leaf is saturated on the regular locus.
Each regular point of $K$ lies on a weak stable manifold
through some point of $K\cap\Lambda=\Gamma_0$. Conversely,
every such manifold is a leaf and is contained in $K$.
This proves the second equality. Applying the first
paragraph to each of these weak stable manifolds shows
that its closure contains $\Gamma_0$, and hence $K$ by
saturation and closedness.

For the last assertion, take a compact neighbourhood $V_1$
of $K$ disjoint from $B$, from $S\setminus K$, and from the
other basic sets. A point whose whole positive orbit stays
in $V_1$ belongs to $K$. Indeed, a regular such point lies
on a Julia leaf and its positive limit lies in $\Gamma_0$.
By \eqref{eq:julia-stable} it is weakly stable to a point of
$\Lambda$ with the same positive limit set. That point lies
in $\Gamma_0$ since there is no incoming arrow. The original
point is therefore in $W^{ws}(\Gamma_0)\subset K$.
Consequently
\[
    \bigcap_{t\geq 0}\Phi^{-t}(V_1)=K.
\]
For sufficiently large $T$ the compact neighbourhood
$\bigcap_{0\leq t\leq T}\Phi^{-t}(V_1)$ is contained in
$\operatorname{int}(V_1)$. It is invariant under $-W$. While
a negative orbit segment stays in $V_1$, each point of that
segment still has its next $T$ units of positive orbit in
$V_1$, so the segment cannot reach $\partial V_1$.
The negative images of this compact neighbourhood shrink to
$K$. We may thus choose two compact neighbourhoods
$C_1\subset\operatorname{int}(C_2)$ of $K$ in
$\operatorname{int}(V_1)$, invariant under $-W$, such that
$\Phi^{-T_1}(C_2)\subset C_1$ for some $T_1>0$.

Let $\chi$ be a smooth nonnegative function with zero set
$C_1$. The function
\[
    x\longmapsto\int_0^{T_1}\chi(\Phi^{-t}(x))\,dt
\]
has derivative $-\chi(x)$ along $-W$ on $C_2$. It is zero on
$C_1$ and positive on $\partial C_2$. A sufficiently small
positive sublevel in $C_2$ gives the required $V$.
\end{proof}

\subsection{What's left?}\label{sec:complement}

It remains to show that the complement of $K$ contains only
Fatou points. We first use the complex structure of this
complement.

\begin{lemma}\label{lem:stein}
Every component of $\mathbb P^2\setminus K$ is Stein, and
every regular leaf closure meets $K$.
\end{lemma}

\begin{proof}
At a hyperbolic singularity there are holomorphic coordinates
in which the foliation is generated by
$z\partial_z+\lambda w\partial_w$, where
$\lambda\notin\mathbb R$. A closed saturated set containing
regular points tending to the origin contains a local
separatrix. To see this, suppose first that there are
approaching points $(z_j,w_j)$ off the axes. Fix a small $r>0$
and choose complex times $\zeta_j$ satisfying
\[
    \operatorname{Re}\zeta_j=\log(r/|z_j|),\qquad
    \operatorname{Re}(\lambda\zeta_j)=0.
\]
The complex flow along the segment from $0$ to $\zeta_j$
stays in the linearizing bidisc. The endpoints have
$|z|=r$ and $|w|=|w_j|$, and a subsequence tends to a regular
point on the $z$-axis. Closedness and saturation give the
local separatrix. If the approaching points lie on the
axes, saturation gives a separatrix directly.

Let $\Omega$ be a component of $\mathbb P^2\setminus K$. It
is saturated. At a regular boundary point its intersection
with a flow box is a product of a plaque disc and an open
subset of a transverse disc. At a singular boundary point,
$K=\overline{L_0}$ contains a local separatrix by the preceding
argument. A linearizing bidisc with that axis removed is
Stein. Inside this punctured bidisc the intersection with
$\Omega$ is locally Stein by the flow-box argument, so the
intersection is Stein by Docquier--Grauert
\cite{DocquierGrauert}. This proves local pseudoconvexity at
every boundary point of $\Omega$. Takeuchi's theorem implies
that $\Omega$ is Stein \cite{Takeuchi}.

If a leaf closure were disjoint from $K$, it would be compact
in some $\Omega$. At a maximum of a smooth strictly
plurisubharmonic exhaustion on that closure, the closure
contains either a local regular plaque or a local separatrix
through the maximum point. Restriction to this complex disc
contradicts the maximum principle.
\end{proof}

Fix a component $\Omega$ of $\mathbb P^2\setminus K$ and
set $U=\mathbb P^2\setminus\operatorname{int}(V)$. Put
\[
    U_\Omega=U\cap\Omega,\qquad
    Y_\Omega=\partial V\cap\Omega,\qquad
    A_\Omega=\bigcap_{t\geq 0}\Phi^t(U_\Omega).
\]
Here $U_\Omega$ is compact and forward invariant, and $W$
points into it along $Y_\Omega$. Every point of $\Omega$
enters $U_\Omega$ in positive time. The set $A_\Omega$
consists of the orbits that stay in $U_\Omega$ in both time
directions and lies in its interior. There are points of
$\Omega$ in $\operatorname{int}(V)$ since $\partial\Omega
\subset K$. Their positive orbits cross $Y_\Omega$, so it
is nonempty. In fact
\[
    (y,t)\longmapsto\Phi^t(y)
\]
identifies $Y_\Omega\times\mathbb R$ smoothly with
$\Omega\setminus A_\Omega$. The negative half of this product
is $\Omega\setminus U_\Omega$, and its tails approach $K$
uniformly because $V$ traps the reversed flow.

Since $\Omega$ is a Stein surface, $H^1_c(\Omega,\mathcal O(E))=0$
for any holomorphic line bundle $E$, by Serre duality and
Cartan's Theorem~B. We use the corresponding compact-support
solution of $\bar\partial$ twice. First, $Y_\Omega$ is
connected. Otherwise take a smooth function constant on the
far negative tails, with different constants on two components.
Its $\bar\partial$ has compact support. Subtracting a
compactly supported solution gives a holomorphic function
on connected $\Omega$ with different constant values on two
nonempty open sets. Second, a holomorphic section on the
connected collar $\Omega\setminus U_\Omega$ extends to
$\Omega$. Cut the section off towards $U_\Omega$ and solve
$\bar\partial$ with compact support. The resulting holomorphic
section agrees with the original section on the far tail,
and hence on the collar.

Intersecting the complex leaves with $Y_\Omega$ gives a real
one-dimensional foliation. Its tangent line is oriented by
the complex orientation of the leaf and the transverse field
$W$. The holomorphic first integrals of $\mathcal F$ restrict
to transverse coordinates, and the complex normal line is
$N_{\mathcal F}|_{Y_\Omega}$. The Brunella--Ghys classification
\cite{BrunellaFlows,GhysFlows} gives the following alternative
on a closed connected orientable three-manifold. An oriented
real one-dimensional transversely holomorphic foliation admits
a holonomy-invariant transverse Hermitian metric or a nonzero
basic holomorphic section of a positive tensor power of its
normal line. Here a section is basic when its coefficient
in a transverse coordinate is constant along plaques.

In the Riemannian cases, the transverse complex structure makes
an invariant real transverse metric Hermitian by symmetrization.
The remaining models are the Poincar\'e models, M\"obius
suspensions and the dilation quotient \cite[Chapter~6]{Manjarin}.
In the Poincar\'e models the commuting fields $z\partial_z$
in the diagonal case and $w^n\partial_z$ in the resonant form
$(nz+w^n)\partial_z+w\partial_w$ give the normal sections
\cite[Theorems~4.9 and~7.3]{GeigesGonzalo}. The positive-real
diagonal ratios give rotations of the round sphere. In a
M\"obius suspension,
$z\partial_z$ is invariant under a dilation and $\partial_z$
under a translation. In the quotient by
$(z,t)\mapsto(\lambda z,2t)$, $|\lambda|>1$, the transverse
radial field also descends. The lifted transverse complex
structure $I(z)$ is independent of $t$, with the same value
at $z=0$ on both vertical half-lines by continuity. Its
equivariance implies
$\lVert I(z)-I(0)\rVert=\lVert I(\lambda^{-k}z)-I(0)\rVert$
for every $k\geq 0$, so it is constant and the radial field
is holomorphic. On a finite quotient, one averages the metric
over the deck group of a regular cover, or takes the tensor
product of the deck translates of a nonzero section. The
product is nonzero on the intersection of their open dense
nonvanishing sets. This gives the stated alternative.

Suppose the section alternative holds on $Y_\Omega$.
Transport the section along the flow to the collar. In the
product coordinates, the two complex leaf directions over
$\mathbb R$ are the characteristic direction on $Y_\Omega$
and the flow direction. Thus the transported section is
holonomy invariant and holomorphic on the collar. By the
extension just proved it gives a holomorphic section $u$
of $N_{\mathcal F}^{\otimes m}$ on all of $\Omega$. It remains
basic on the regular locus. In a flow box this means that the
derivative of its coefficient along the plaque vanishes.
The vanishing is independent of the flow box. The derivatives
are holomorphic and vanish on the collar, so they vanish
throughout the connected regular locus of $\Omega$.

If $\Omega$ meets $F$, it contains $F$, since $F$ is connected
and disjoint from $K$. Over $F$ the basic section descends
through $\pi$ to a holomorphic section of $(TB)^{\otimes m}$.
This line bundle has negative degree by \eqref{eq:base-genus},
so the section vanishes. If $\Omega$ is disjoint from $F$,
then for each regular $x\in\Omega$ basicness and
\eqref{eq:normal-expansion} give
\[
    \lVert u(\Phi^t(x))\rVert\geq e^{mct}\lVert u(x)\rVert
    \qquad (t\geq 0).
\]
The forward orbit eventually stays in $U_\Omega$, where $u$
is bounded. Hence $u(x)=0$. In both cases $u$ vanishes
identically on $\Omega$, contradicting the original section.
The boundary foliation therefore has an invariant
transverse Hermitian metric.

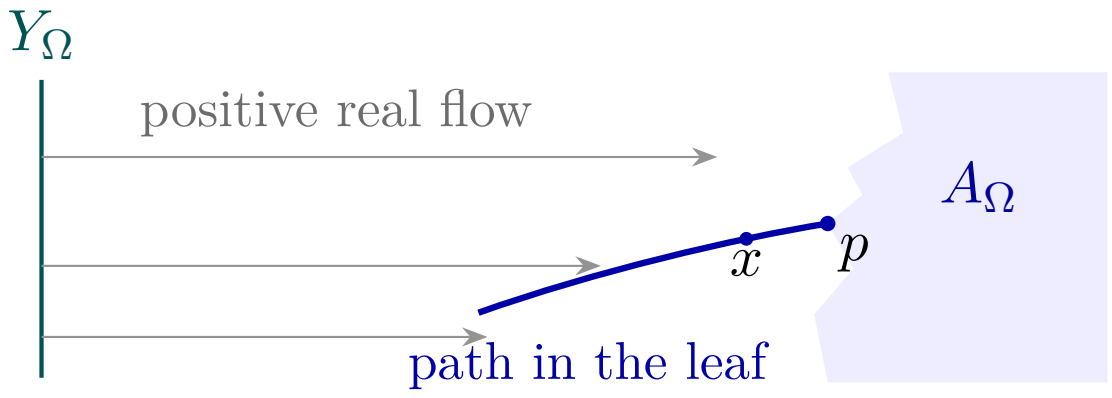
\begin{figure}[htbp]
    \centering
    \begin{tikzpicture}[x=1cm,y=1cm,>=Stealth]
        \fill[blue!7]
            (6.35,0.15) -- (8.2,0.15) -- (8.2,2.2) -- (6.75,2.2)
            -- (6.85,1.8) -- (6.48,1.57) -- (6.58,1.39)
            -- (6.35,1.2) -- (6.52,0.9) -- (6.26,0.6) -- cycle;
        \draw[teal!65!black,thick] (1.15,0.18) -- (1.15,2.15);
        \node[teal!65!black,above] at (1.15,2.15) {$Y_\Omega$};
        \node[blue!60!black] at (7.35,1.44) {$A_\Omega$};
        \draw[gray!85,->] (1.15,0.45) -- (4.1,0.45);
        \draw[gray!85,->] (1.15,0.92) -- (4.85,0.92);
        \draw[gray!85,->] (1.15,1.64) -- (5.62,1.64);
        \node[above,font=\small,gray!85!black] at (3.1,1.64)
            {positive real flow};
        \draw[blue!65!black,very thick]
            (4.04,0.61) .. controls (4.8,0.88) and (5.73,1.1)
            .. (6.35,1.2) coordinate[pos=0.74] (x) coordinate (p);
        \fill[blue!65!black] (x) circle[radius=1.3pt];
        \fill[blue!65!black] (p) circle[radius=1.45pt];
        \node[below,inner sep=2pt] at (x) {$x$};
        \node[below right,inner sep=2pt] at (p) {$p$};
        \node[below,blue!65!black,font=\small] at (4.76,0.55)
            {path in the leaf};
    \end{tikzpicture}
    \caption{At the first point $p$ of the path in $A_\Omega$,
    the time from $Y_\Omega$ tends to infinity as $x$ approaches $p$.}
    \label{fig:plaque}
\end{figure}

Transport this metric along $W$ to $\Omega\setminus A_\Omega$.
As with the section, the product description makes it
invariant under leaf holonomy. If $\Omega$ contains a
regular Julia point, its positive orbit has a limit point
in $A_\Omega\cap J$. This point is regular because every
singularity is a source. Let $L$ be its Julia leaf. By
Lemma~\ref{lem:stein}, $\overline L$ meets $K$, so $L$ also
meets the collar. Follow a path in $L$ from the collar to
its first point $p$ in $A_\Omega$ (Figure~\ref{fig:plaque}).

For $x$ just before $p$ on the path, write
$x=\Phi^{\tau(x)}(y)$, with $y\in Y_\Omega$. The time is
positive close to $p$ because $p\in\operatorname{int}(U_\Omega)$.
Then $\tau(x)\to+\infty$ as $x\to p$. Otherwise compactness of
$Y_\Omega$ would make $p$ a bounded-time flow image of the
boundary. By holonomy invariance and
\eqref{eq:normal-expansion}, the transported length satisfies
\[
    \lVert v\rVert_{\mathrm{inv},x}
    =
    \bigl\lVert (D_\perp\Phi^{\tau(x)})^{-1}v
        \bigr\rVert_{\mathrm{inv},y}
    \leq C e^{-c\tau(x)}\lVert v\rVert_x ,
\]
where $C$ is uniform on $Y_\Omega$. Near $p$ the path lies
in a single plaque. In a holomorphic transverse coordinate
the metric has a fixed positive coefficient on that part
of the path. The estimate forces the coefficient to tend
to zero, a contradiction.

It follows that all regular Julia points are in $K$. Every
singularity lies in the closure of a regular Julia leaf,
as shown in Section~\ref{sec:fatou-julia}. Since $K\subset J$
is closed, we obtain
\begin{equation}\label{eq:julia-repeller}
    J=K=\overline{L_0}.
\end{equation}
Lemma~\ref{lem:repeller} then gives $\overline L=J$ for every
regular Julia leaf $L$.

\section{A Fatou leaf}\label{sec:fatou-leaf}

Let $L$ be a Fatou leaf. By Lemma~\ref{lem:stein} and
\eqref{eq:julia-repeller}, its closure meets $J$. If the
intersection contains a regular point, then $\overline L$
contains the corresponding Julia leaf by saturation. If
the intersection contains a singularity, the local
separatrix argument in Lemma~\ref{lem:stein} puts a
separatrix in $\overline L$. Its holonomy has a multiplier
of modulus different from one, so it belongs to a Julia
leaf. In both cases $\overline L$ contains a regular Julia
leaf and hence all of $J$. Since $L$ is a fibre of the
Fatou fibration, it is closed in $F$. We have proved
\begin{equation}\label{eq:fatou-closure}
    \overline L=L\cup J .
\end{equation}

The boundary of $F$ in $\mathbb P^2\setminus S$ is
nonempty, since this regular locus is connected and
contains both Fatou and Julia leaves. The boundary is
saturated there, as is seen in a flow box, and it contains
a regular Julia leaf. Since that leaf is dense in $J$,
closedness gives $J\subseteq\partial F$. The reverse
inclusion follows from openness of $F$. Thus $J=\partial F$
and $F$ is dense.

It also follows that
\begin{equation}\label{eq:common-closure}
    J=\bigcap_{L\ \mathrm{regular}}\overline L .
\end{equation}
In particular every regular leaf accumulates at every
singularity, so there is no exceptional minimal set.

\section{The support of the harmonic current}\label{sec:current}

A directed harmonic current here is a positive current
of bidegree $(1,1)$ satisfying $dd^cT=0$ and
$T\wedge\alpha=0$ for every local holomorphic $1$-form
$\alpha$ defining $\mathcal F$, where
$dd^c=(i/\pi)\partial\bar\partial$. A closed current satisfies
$dT=0$. We normalize the harmonic current by
\[
    \int_{\mathbb P^2}T\wedge\omega_{\mathrm{FS}}=1,
\]
where $\omega_{\mathrm{FS}}$ is the Fubini--Study form.
The singularities are hyperbolic, and
Section~\ref{sec:fatou-julia} showed that there is no
invariant algebraic curve. Brunella's theorem excludes
nonzero directed positive closed currents
\cite{BrunellaMeasures}. It follows that every leaf is
hyperbolic as a Riemann surface \cite{DinhNguyenSibony}.
In particular, the simply connected Fatou fibres are
biholomorphic to the unit disc.

Dinh, Nguy\^en and Sibony give a unique normalized directed
harmonic current $T$ and show that the Nevanlinna currents
of every regular leaf converge to it
\cite[Theorem~1.1]{DinhNguyenSibony}. Since those currents
are carried by the leaf, $\operatorname{supp} T$ is contained
in its closure. Conversely, $\operatorname{supp} T$ contains a
regular point. If $T$ were supported on $S$, a smooth test
function equal to the squared coordinate norm near one
singularity and supported away from the others would
contradict $dd^cT=0$ whenever there is positive mass there.
In a regular flow box the local disintegration of $T$
has positive harmonic densities along plaques. Hence the
support is saturated in the regular locus. Taking a leaf
through a regular point in the support gives the reverse
inclusion in
\begin{equation}\label{eq:current-support}
    \operatorname{supp} T
       =\bigcap_{L\ \mathrm{regular}}\overline L .
\end{equation}
This is the description of the limit set in
\cite[Section~2.5]{DeroinDupontKleptsynLimit}.
Together with \eqref{eq:common-closure} it proves
$\operatorname{supp} T=J$ and completes the proof of
Theorem~\ref{thm:main}.

\section{The Jouanolou foliation}\label{sec:applications}

The field $V_d$ in \eqref{eq:jouanolou-field} has zero
divergence and is nowhere zero outside the origin. Set
$Q(z)=|z_1|^2+|z_2|^2+|z_3|^2$. In \cite[Theorem~6.1]{Gehlawat}
it is proved that for suitable $\varepsilon,\eta>0$ the
potential
\[
    H_{\varepsilon,\eta}(z)
    =
    \sum_{j=1}^3
    \bigl(|z_j|^2+\eta Q(z)\bigr)^{(d+1)/2}
    +\varepsilon Q(z)^{(d+1)/2}
\]
satisfies $P_B(H_{\varepsilon,\eta})$ and has positive
projective Levi form. The same potential satisfies
$P_S(H_{\varepsilon,\eta})$ by \cite[Proposition~6.3]{Gehlawat}.
Thus $\mathcal J_d\in\mathcal C_{H_{\varepsilon,\eta}}(d)$.
With $H_{\varepsilon,\eta}$ fixed, the nonvanishing, sink and
source conditions persist in a neighbourhood of $\mathcal J_d$
\cite[Section~7]{Gehlawat}. The positive projective Levi form is
independent of the perturbation. Hence the same class
$\mathcal C_{H_{\varepsilon,\eta}}(d)$ contains this neighbourhood.

To pass to conjugate foliations, suppose that
$h\colon\mathbb P^2\to\mathbb P^2$ is a topological conjugacy
from a foliation $\mathcal F_0$ satisfying
Theorem~\ref{thm:main} to a holomorphic foliation
$\mathcal F_1$ of the same degree. Hyperbolicity of the
singularities is preserved by topological conjugacy
\cite{CamachoLinsNetoSadIndex}
\cite[Section~12]{DeroinDupontKleptsynCurrent}.

On paired small flow boxes, $h$ carries pieces of plaques into
plaques. In fact, projection of the image of a connected
plaque piece lies in the countable intersection of a leaf
with a transversal, so the projection is constant. Applying
this to $h^{-1}$ as well gives homeomorphisms of transverse
coordinates that conjugate holonomy germs. A finite collection
of such boxes suffices to obtain complete transversals. Every
leaf meets the compact complement of small linearizing
neighbourhoods of the singularities.

The transverse homeomorphisms transport the compact generating
reductions and preserve the property that all holonomy germs
extend to a common neighbourhood. In bounded transverse charts,
normality follows from Montel's theorem
\cite[Definition~2.7 and Remark~2.8]{Asuke}.
The Fatou set in Asuke's definition is therefore transported by
$h$. Its leaves are the fibres of $\pi\circ h^{-1}$. Small
transversals give complex charts on the leaf space of this
fibration. Its fibres have trivial holonomy, so the comparison
for wandering components applies again.
It follows that
\[
    F(\mathcal F_1)=h(F(\mathcal F_0)),
    \qquad J(\mathcal F_1)=h(J(\mathcal F_0)).
\]
Density of $F$, the formulas for the leaf closures and
accumulation at every singularity now pass under $h$.

There is no invariant algebraic curve for $\mathcal F_1$.
The inverse image of such a curve by $h$ would be an
analytic curve in the regular flow boxes of $\mathcal F_0$,
since it is a closed union of plaques with locally finite
intersection with a transversal. It extends across the
finite singular set by Remmert--Stein and is algebraic by
Chow's theorem. This contradicts the absence of invariant
algebraic curves for $\mathcal F_0$. The argument of
Section~\ref{sec:current} applies to $\mathcal F_1$, so the
support of its unique current is the intersection of
its leaf closures, which is $J(\mathcal F_1)$.

By \cite[Theorem~1.1]{Gehlawat}, $\mathcal J_d$ is
structurally stable. Each conjugacy class in the
structurally stable locus is relatively open, and hence
each connected component is contained in a single conjugacy
class. This proves Corollary~\ref{cor:jouanolou}.

\paragraph{Conclusion.}
For every $d\geq 2$, $\mathcal J_d$ and all sufficiently close
degree-$d$ foliations are potential-compatible and structurally
stable. They have $d^2+d+1$ hyperbolic singularities and no
invariant algebraic curve. The Fatou set is open and dense, and
is a smooth disc bundle over a compact Riemann surface of genus
$d(d+1)/2$ with holomorphic projection. Each regular leaf is
biholomorphic to a disc or an annulus, with at most countably
many annuli \cite[Theorem~1.2 and Section~8]{Gehlawat}.
The Julia set $J=\partial F$ is the support of the unique
normalized directed harmonic current and the closure of each
Julia leaf, including every separatrix leaf. The closure of a
Fatou leaf $L$ is $L\cup J$. On a small transversal through a
regular Julia point, $J$ has empty interior and no isolated points
(Section~\ref{sec:julia-transverse}). Every regular leaf accumulates
at all the singularities. There are no dense leaves or exceptional
minimal sets.

\section{Remarks and questions}\label{sec:questions}

\subsection{The decomposition and the support}

Asuke computed the Fatou and Julia sets of several linear
foliations on $\mathbb P^2$ with invariant lines
\cite[Examples~5.11 and~5.12]{AsukePseudogroups}
\cite[Example~3.11]{AsukeSingular}. He also discusses the case
$S\subsetneq J\subsetneq\mathbb P^2$ and the possible location
of exceptional minimal sets \cite[Proposition~4.5]{AsukeSingular}.
Alvarez and Deroin gave a nontrivial decomposition for
$\mathcal J_2$, which has no invariant algebraic curve
\cite[Proposition~7.1 and Section~12]{AlvarezDeroin}.
Theorem~\ref{thm:main} gives $J=\partial F$ and describes the
closures of the leaves in both sets.

For a class of polynomial foliations, Dinh and Sibony showed
that the support of the unique current is the line at infinity
\cite{DinhSibonyLine}. For $\mathcal J_2$, Deroin,
Dupont and Kleptsyn observed that the support lies in the Julia
set and contains a local separatrix
\cite[Section~12]{DeroinDupontKleptsynCurrent}. Every regular
leaf in the support is dense there, so this identifies the support
as the closure of a separatrix leaf in degree two. The support is
proper. If it had interior, its boundary would contain a regular
leaf, whose closure would lie in the boundary.

For the foliations in Theorem~\ref{thm:main} and
Corollary~\ref{cor:jouanolou}, let $\sigma$ be either local
separatrix at any singularity. The regular leaf $L_\sigma$
containing its punctured germ is a Julia leaf, since its
holonomy has a germ whose iterates have unbounded derivatives.
Thus
\[
    \overline{L_\sigma}=J=\operatorname{supp}T .
\]
The support has empty interior because $F$ is dense.

\subsection{Singularities in leaf closures}

Corr\^ea and Reis bound the number of singularities in each
regular leaf closure of $\mathcal J_d$ from below by
\[
    \max\{k_d,3k_d-3\}, \qquad k_d=\lfloor(d+1)/2\rfloor.
\]
They also construct an open saturated set of leaves that
accumulate at every singularity.
Both conclusions persist near $\mathcal J_d$
\cite[Theorem~3 and Corollary~28]{CorreaReis}.

The absence of exceptional minimal sets already gives
accumulation at every singularity for $\mathcal J_d$ when
combined with symmetry and unique ergodicity. The support of
$T$ contains the closure of a regular leaf and hence contains
a singularity. The support is invariant under the symmetries of
$\mathcal J_d$ by uniqueness of the normalized current.
Since the symmetries act transitively on the singularities,
the support contains them all. The support is contained in
every regular leaf closure by the ergodic theorem.
%Deroin discusses the symmetry argument in low degrees
%\cite[Section~4.1]{Deroin}.

For the unperturbed $\mathcal J_d$, this argument also locates
both separatrices at each singularity in the support. At
$[1:1:1]$ the support contains a separatrix by the local
argument of Lemma~\ref{lem:stein}. The two eigenvalues there are
nonreal conjugates \cite[Remark~17]{CorreaReis}, so complex
conjugation exchanges the two separatrices. The support is
invariant under complex conjugation by \eqref{eq:current-support}.
The projective symmetries then give both separatrices at every
singularity. Theorem~\ref{thm:main} identifies this support with
the Julia set and describes all leaf closures throughout the
class of potential-compatible foliations.

\subsection{Questions}\label{sec:julia-transverse}

On a transverse disc at a regular Julia point, the intersection
with $J$ is relatively closed and has empty interior. It also
has no isolated points. Indeed, an isolated point would give a
flow box in which $J$ consists of one plaque of a leaf $L$.
Every Julia leaf is dense in $J$, so it meets this plaque and
coincides with $L$. Holonomy transports the isolated plaque
along $L$. Thus $J\setminus S$ would be a closed analytic curve
in $\mathbb P^2\setminus S$, with algebraic closure by
Remmert--Stein and Chow. This is impossible here. For
$\mathcal J_d$, the absence of isolated transverse Julia points
was established in \cite[Theorem~1.3]{Gehlawat}.

Total disconnectedness on a transversal is part of Deroin's
conjecture \cite[Conjecture~4.2]{Deroin}. In degree two, the
transverse measure of $T$ has Hausdorff dimension $1/4$
\cite[Corollary~0.4]{DeroinDupontKleptsynCurrent}.

\begin{problem}
For $d\geq 2$, is the Julia set of $\mathcal J_d$ totally
disconnected on small transverse discs through regular Julia
points? What is the Hausdorff dimension of its intersection
with such a disc?
\end{problem}

For each $d\geq 2$ the class $\mathcal C_H(d)$ contains a
neighbourhood of $\mathcal J_d$ for the potential in
Section~\ref{sec:applications}. The foliations in that
neighbourhood are topologically conjugate to $\mathcal J_d$.

\begin{problem}
For some $d\geq 2$, is there a potential-compatible foliation
of degree $d$ outside the topological conjugacy class of
$\mathcal J_d$?
\end{problem}

The conditions $P_B(H)$ and $P_S(H)$, together with positivity
of the Levi form in every non-radial direction, imply structural
stability \cite[Theorem~7.1]{Gehlawat}. Deroin asks a related
question about foliations of Jouanolou type
\cite[Problem~4.8]{Deroin}. A structurally stable foliation with
a dense leaf would give a negative answer to the following
problem. Indeed, a Julia leaf stays in $J$, and a Fatou leaf
misses the open inverse image of the complement of its base
point under $\pi$.

\begin{problem}
Does every structurally stable foliation of degree $d\geq 2$
admit a compatible potential?
\end{problem}

\noindent For the last problem we use the decomposition defined by
holonomy in \cite{Asuke}.

\begin{problem}
Suppose that $\mathcal F$ has degree $d\geq 2$, all its
singularities are hyperbolic, and it has no invariant algebraic
curve. If the Fatou set $F$ is nonempty, must it be dense? Is $J$ the support
of the unique directed harmonic current?
\end{problem}

\section*{Declaration of generative AI use}

The author used ChatGPT while preparing this manuscript to
explore and check mathematical arguments and to obtain Figure~\ref{fig:plaque}. The author takes full responsibility for the correctness and final content of the manuscript.

\section*{Acknowledgements}
The author acknowledges support from the DST INSPIRE Faculty research grant (DST/IN-SPIRE/04/2024/003868) and the Research Initiation Grant (IITJ/R\&D-/IGRC/2025-26/53) from IIT Jodhpur.

%\clearpage


\begin{thebibliography}{99}

\enlargethispage{2\baselineskip}

\bibitem{AlvarezDeroin}
A. Alvarez and B. Deroin,
\href{https://doi.org/10.1007/s10240-024-00153-x}
    {\emph{Stabilit\'e structurelle du feuilletage de Jouanolou de degr\'e~2}},
Publ. Math. Inst. Hautes \'Etudes Sci. \textbf{141} (2025), 191--247.

\bibitem{Asuke}
T. Asuke,
\href{https://doi.org/10.5802/aif.2547}
    {\emph{A Fatou--Julia decomposition of transversally holomorphic foliations}},
Ann. Inst. Fourier (Grenoble) \textbf{60} (2010), no.~3, 1057--1104.

\bibitem{AsukePseudogroups}
T. Asuke,
\href{https://doi.org/10.5802/afst.1369}
    {\emph{On Fatou--Julia decompositions}},
Ann. Fac. Sci. Toulouse Math. (6) \textbf{22} (2013), no.~1, 155--195.

\bibitem{AsukeSingular}
T. Asuke,
\href{https://doi.org/10.2969/jmsj/81338133}
    {\emph{On Fatou and Julia sets of foliations}},
J. Math. Soc. Japan \textbf{72} (2020), no.~4, 1145--1159.

\bibitem{BrunellaFlows}
M. Brunella,
\href{https://doi.org/10.1007/s002220050098}
    {\emph{On transversely holomorphic flows I}},
Invent. Math. \textbf{126} (1996), no.~2, 265--279.

\bibitem{BrunellaMeasures}
M. Brunella,
\emph{Inexistence of invariant measures for generic rational
differential equations in the complex domain},
Bol. Soc. Mat. Mexicana (3) \textbf{12} (2006), no.~1, 43--49.
%\href{https://www.smm.org.mx/boletin_anterior/v12/n1.pdf#page=43}
%    {Journal PDF}.

\bibitem{CamachoDeFigueiredo}
C. Camacho and L. H. de Figueiredo,
\href{https://doi.org/10.1017/S0143385701001365}
    {\emph{The dynamics of the Jouanolou foliation on the complex
    projective 2-space}},
Ergodic Theory Dynam. Systems \textbf{21} (2001), no.~3, 757--766.

\bibitem{CamachoLinsNetoSadIndex}
C. Camacho, A. Lins Neto and P. Sad,
\href{https://doi.org/10.4310/jdg/1214438995}
    {\emph{Topological invariants and equidesingularization for
    holomorphic vector fields}},
J. Differential Geom. \textbf{20} (1984), no.~1, 143--174.

\bibitem{CamachoLinsNetoSad}
C. Camacho, A. Lins Neto and P. Sad,
\href{https://doi.org/10.1007/BF02698548}
    {\emph{Minimal sets of foliations on complex projective spaces}},
Inst. Hautes \'Etudes Sci. Publ. Math. \textbf{68} (1988), 187--203.

\bibitem{CorreaReis}
M. Corr\^ea and F. Reis,
\emph{Singularities in leaf closures on complex surfaces},
preprint, 2026.
\href{https://arxiv.org/abs/2611.12402}{arXiv:2611.12402}.

\bibitem{Deroin}
B. Deroin,
\href{https://doi.org/10.1137/25M1807186}
    {\emph{Structural stability in moduli spaces of foliations on complex
    algebraic surfaces}},
in Proceedings of the International Congress of Mathematicians 2026,
Vol.~5, SIAM, 2026, pp.~100--115.

\bibitem{DeroinDupontKleptsynLimit}
B. Deroin, C. Dupont and V. Kleptsyn,
\href{https://doi.org/10.1007/s00208-023-02590-1}
    {\emph{Convexity of complements of limit sets for holomorphic
    foliations on surfaces}},
Math. Ann. \textbf{388} (2024), no.~3, 2727--2753.

\bibitem{DeroinDupontKleptsynCurrent}
B. Deroin, C. Dupont and V. Kleptsyn,
\emph{The dimension of harmonic currents on foliated complex surfaces},
preprint, 2025.
\href{https://arxiv.org/abs/2503.09152}{arXiv:2503.09152}.

\bibitem{DinhNguyenSibony}
T.-C. Dinh, V.-A. Nguy\^en and N. Sibony,
\href{https://doi.org/10.1215/00127094-2022-0044}
    {\emph{Unique ergodicity for foliations on compact K\"ahler surfaces}},
Duke Math. J. \textbf{171} (2022), no.~13, 2627--2698.

\bibitem{DinhSibonyLine}
T.-C. Dinh and N. Sibony,
\href{https://doi.org/10.1007/s00222-017-0744-2}
    {\emph{Unique ergodicity for foliations in $\mathbb P^2$
    with an invariant curve}},
Invent. Math. \textbf{211} (2018), no.~1, 1--38.

\bibitem{DocquierGrauert}
F. Docquier and H. Grauert,
\href{https://doi.org/10.1007/BF01360084}
    {\emph{Levisches Problem und Rungescher Satz f\"ur Teilgebiete
    Steinscher Mannigfaltigkeiten}},
Math. Ann. \textbf{140} (1960), 94--123.

\bibitem{FisherHasselblatt}
T. Fisher and B. Hasselblatt,
\href{https://doi.org/10.4171/200}
    {\emph{Hyperbolic Flows}},
Zurich Lectures in Advanced Mathematics, EMS Publishing House, 2019.

\bibitem{FornaessSibony}
J. E. Forn{\ae}ss and N. Sibony,
\href{https://doi.org/10.1007/s00039-009-0043-1}
    {\emph{Unique ergodicity of harmonic currents on singular foliations
    of $\mathbb P^2$}},
Geom. Funct. Anal. \textbf{19} (2010), no.~5, 1334--1377.

\bibitem{Gehlawat}
S. Gehlawat,
\emph{Structural stability of the Jouanolou foliations in every degree},
preprint, 2026.
\mbox{\href{https://arxiv.org/abs/2609.35597}{arXiv:2609.35597}}.

\bibitem{GeigesGonzalo}
H. Geiges and J. Gonzalo P\'erez,
\href{https://doi.org/10.4171/LEM/62-3/4-8}
    {\emph{Transversely holomorphic flows and contact circles on spherical
    3-manifolds}},
Enseign. Math. \textbf{62} (2016), no.~3-4, 527--567.

\bibitem{GhysFlows}
\'E. Ghys,
\href{https://doi.org/10.1007/s002220050099}
    {\emph{On transversely holomorphic flows II}},
Invent. Math. \textbf{126} (1996), no.~2, 281--286.

\bibitem{GhysGomezMontSaludes}
\'E. Ghys, X. G\'omez-Mont and J. Saludes,
\emph{Fatou and Julia components of transversely holomorphic foliations},
in Essays on Geometry and Related Topics, Monogr. Enseign. Math.,
vol.~38, L'Enseignement Math\'ematique, Geneva, 2001, pp.~287--319.
%\href{https://www.math.stonybrook.edu/~jackfest/Talks/GomezMont-GhysSaludesFatouJulia.pdf}
%    {Article PDF}.

\bibitem{IlyashenkoICM}
Yu. S. Il'yashenko,
\emph{Global and local aspects of the theory of complex
differential equations},
in Proceedings of the International Congress of Mathematicians
(Helsinki, 1978), Vol.~2, Academia Scientiarum Fennica, Helsinki,
1980, pp.~821--826.
%\href{https://www.mathunion.org/fileadmin/ICM/Proceedings/ICM1978.2/ICM1978.2.ocr.pdf#page=317}
%    {Proceedings PDF}.

\bibitem{IlyashenkoHilbert}
Yu. S. Ilyashenko,
\href{https://doi.org/10.1090/S0273-0979-02-00946-1}
    {\emph{Centennial history of Hilbert's 16th problem}},
Bull. Amer. Math. Soc. (N.S.) \textbf{39} (2002), 301--354.

\bibitem{Jouanolou}
J.-P. Jouanolou,
\href{https://doi.org/10.1007/BFb0063393}
    {\emph{\'Equations de Pfaff alg\'ebriques}},
Lecture Notes in Math., vol.~708, Springer, Berlin, 1979.

\bibitem{KhudaiVerenov}
M. G. Khudai-Verenov,
\emph{A property of the solutions of a differential equation},
Mat. Sb. (N.S.) \textbf{56(98)} (1962), 301--308.
%\href{https://www.mathnet.ru/eng/sm4624}{Math-Net.Ru}.

\bibitem{LorayRebelo}
F. Loray and J. Rebelo,
\href{https://doi.org/10.1007/s10097-002-0049-6}
    {\emph{Minimal, rigid foliations by curves on $\mathbb{CP}^n$}},
J. Eur. Math. Soc. \textbf{5} (2003), no.~2, 147--201.

\bibitem{Manjarin}
M. Manjar\'in Arcas,
\emph{Study of a class of compact complex manifolds},
Ph.D. thesis, Universitat Aut\`onoma de Barcelona, 2006.
\href{https://hdl.handle.net/10803/3092}{hdl:10803/3092}.

\bibitem{Takeuchi}
A. Takeuchi,
\href{https://doi.org/10.2969/jmsj/01620159}
    {\emph{Domaines pseudoconvexes infinis et la m\'etrique riemannienne
    dans un espace projectif}},
J. Math. Soc. Japan \textbf{16} (1964), 159--181.

\end{thebibliography}
\end{document}